\documentclass[11pt]{amsart}
\usepackage{amssymb, amscd, amsmath, amsthm, epsf, epsfig, latexsym,color} 
\usepackage{hyperref}
\usepackage{float}

\usepackage[T1]{fontenc}
\usepackage{tgschola}

\usepackage{comment}

\usepackage{cutwin}
\usepackage{graphicx}

\usepackage{tasks}
\usepackage{amssymb}

\usepackage{pinlabel}
 \usepackage{tikz-cd}
 \usepackage{wrapfig}
 \usepackage{caption}
 
 \usepackage[inline]{enumitem}

\newcommand{\CP}{\mathbb{CP}}
\newcommand{\bCP}{\overline{\mathbb{CP}}}

\newcommand{\TryPackage}[3]{\IfFileExists{#1.sty}{\usepackage{#1}#2}{#3}
}
\TryPackage{mathrsfs}{\renewcommand{\mathcal}{\mathscr}}{%
        \TryPackage{eucal}{}{}}

\newcommand{\ZZ}{{\mathbb Z}}
\newcommand{\RR}{{\mathbb R}}

\newcommand{\TT}{{\mathbb T}}

\newcommand{\sur}{{\rm Sur}}

\def\Nbd#1{{\rm Nbd}({#1})}

\graphicspath{ {figures/} }

\theoremstyle{definition}

\newtheorem{df}{Definition}[section]

\theoremstyle{plain}

\newtheorem{thm}[df]{Theorem}

\newtheorem{cor}[df]{Corollary}
\newtheorem{lem}[df]{Lemma}
\newtheorem{prop}[df]{Proposition}

\numberwithin{equation}{section}

\date{October 10, 2026}

 \author{Scott Baldridge}  
 \author{Paul Kirk}

 \opencutright
\renewcommand{\windowpagestuff}

\begin{document}

\title{A symplectic genus 2 surface in an exotic $\CP^2\#2\bCP^2$ with simply connected complement}

 \maketitle
%%%%%%%%%%%%%%%%%%% 
\begin{abstract}
Let $B$ denote the simply connected minimal symplectic closed 4-manifold  homeomorphic to $\CP^2\#2\bCP^2$ constructed in \cite{K}.  We show that $B$ contains a square-zero genus-two symplectic surface $\Sigma$ with trivial normal bundle and simply connected complement. \end{abstract}
\setcounter{tocdepth}{1}
%\tableofcontents

\section{Introduction}
 In the article \cite{K}, a minimal symplectic 4-manifold    homeomorphic (but not diffeomorphic) to $\CP^2\# 2\bCP^2$ is constructed.
The manifold is constructed similarly to Akhmedov-Park's example  \cite{AP2}, and was denoted $Z_{AP}$ in \cite{K}.  We call it $B$ here to avoid awkward subscripts.
 It is a symplectic sum of two closed symplectic 4-manifolds $P, R$ along a genus two surface
 $$B=P\#_\Sigma R$$
 The construction of $B$ in \cite{K} is robust and explicit enough to provide, in concert with  \cite[Theorem 2]{BK}, a proof of the following theorem.

\begin{thm}\label{thm2} For any $k\in\{0,1,2,\cdots\}$, let $B_k$ be the symplectic sum of $B$ and $k$ copies of $P$ along
$k$ parallel copies of $\Sigma$ in $B$.  Then $B_k$ is a minimal symplectic 4-manifold homeomorphic but not diffeomorphic to $(2k+1)\CP^2\#(2k+2)\bCP^2$, and contains a framed genus 2 symplectic surface $\Sigma$ with simply connected complement. 
\end{thm}

The proof in the case $k=0$, stated below as Theorem \ref{thm1}, occupies most of this article.  The cases $k\ge 1$ follow quickly by induction, and are taken up in the last section, which also recalls how surgery on a certain Lagrangian torus in $B_k$ can be used as a ``crank'' to produce infinitely many distinct 
smooth structures $B_{k,n}$ on $B_k$, in the manner pioneered by Fintushel-Stern:
\begin{cor} There exists an infinite set of pairwise non-diffeomorphic 4-manifolds each homeomorphic to $B_k$, and each containing a smooth framed genus two surface with simply connected complement. \label{cor:infinite-many}
\end{cor}

The existence of minimal symplectic and exotic  $(2k+1)\CP^2\#(2k+2)\bCP^2$ is known \cite{AP2}. What is new here is that the pair $(B,\Sigma)$ can be used as a low-cost fundamental group killing machine: given a minimal symplectic non-ruled 4-manifold $M$ containing an embedded symplectic genus two surface $\Sigma$ with trivial normal bundle,
the symplectic sum $M\#_\Sigma B$ is again minimal  and satisfies 
$$\pi_1(M\#_\Sigma B)=\pi_1(M)/\pi_1(\Sigma), $$  with cost
$$\sigma(M\#_\Sigma B)=\sigma(M) -1 \text{ and  } \chi(M\#_\Sigma B)=\chi(M)+9.
 $$
  
  \bigskip

\noindent{\bf AI-assisted proofreading and formal verification.}
The article was written, all pictures were drawn, and all results were proved entirely by the authors without assistance from any AI model. A September 22, 2026 version of the paper was subjected to the Adversarial Mathematical Manuscript Audit (AMMA) system, a mathematical article proofreading and checking system developed by Scott Baldridge using ChatGPT. AMMA found several minor typographical and notational errors and one unsupported tangential assertion. The unnecessary assertion was removed and the remaining typos were corrected by the authors.  A final AMMA audit found no mathematical issues.  The authors acknowledge that this process improved the human readability of the article.

A Lean~4 formalization was created using the AMMA system and verified by the Lean~4 kernel.
As an independent semantic check of the formalization, AMMA was then asked, without access to this manuscript, to reconstruct a separate human-readable manuscript from the Lean~4 files. This was then compared to the authors' manuscript to ensure that the two have the same mathematical content.  The Lean~4 files, the comparison record, and cryptographic hashes binding them to this exact version of the manuscript are included in the arXiv ancillary folder for this article (v1).

 \section{Summary of needed results from \cite{K}}
   Our proof  of Theorem  \ref{thm2} requires elements of the proof that $B$ is simply connected given in \cite{K}. It also requires Theorem 2 of \cite{BK}.   Finally, it requires a separate geometric argument, presented below as Proposition \ref{Pcomp}.  These are   then carefully ordered in a cancellation sequence in which the core of the last Luttinger surgery is the desired Lagrangian torus $T$.
We recall  the notation and theorems from \cite{K} in sufficient detail so that the proofs  can be easily followed. 
 
 In what follows,  the inverse of the path $\gamma(t)$ is denoted $\bar{\gamma}(t):=\gamma(1-t),$ 
and   the inverse of a group element $ g$ is denoted $\bar{g}$.

\subsection{The 4-manifold $\TT^4_\sur$} 
\begin{wrapfigure}[15]{r}{0.35\textwidth}
 \begin{center}
 \vskip-.2in
 \includegraphics[width=2.4in]{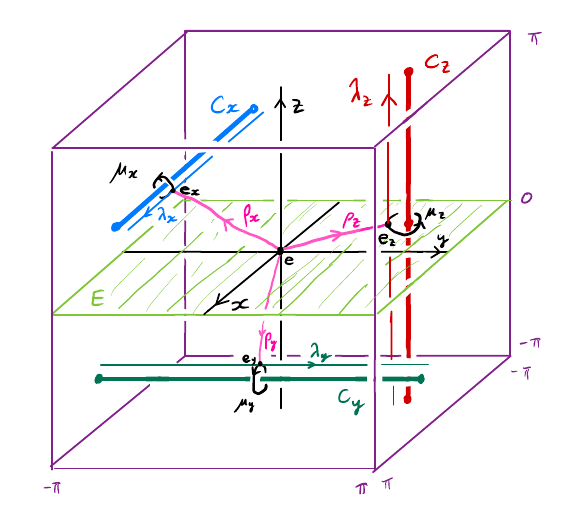}
 \vskip-.2in
 \caption{\label{figCfig}}
 \end{center}
 \end{wrapfigure}
  The 4-torus $\TT^4=(\RR/2\pi \ZZ)^4$ with its usual symplectic form contains two Lagrangian tori
   $$T_x=\{(x, -\tfrac\pi 2, \tfrac\pi 2,t)\}\text{ and }T_y=\{(\tfrac\pi 2,y, -\tfrac\pi 2,t)\}\hskip2.5in$$ and two symplectic tori 
   $$T_z=\{(-\tfrac\pi 2, \tfrac\pi 2,z,t)\} \text{ and }E=\{(x,y,0,0)\}.\hskip2.5in$$ The symplectic tori are dual, and disjoint from the Lagrangian tori.  We write $T_x=C_x\times S^1, ~T_y=C_y\times S^1$, and $T_z=C_z\times S^1$, where $C_x,C_y,C_z$ is the link in $\TT^3$ illustrated in Figure \ref{figCfig} in the fundamental domain $[-\pi,\pi]^3$.

 Take the base point to be $e=(0,0,0,0)$ and define based loops
 $$x=(\theta, 0,0,0),~y=(0, \theta,  0,0),~z=(0,0,\theta,0),~t=(0,0,0,\theta),~ \theta\in S^1.$$
The loops $x,y,z$  are illustrated in Figure \ref{figCfig}.
Also illustrated are line segments $\rho_x, \rho_y,\rho_z$ which start at $e$ and end on the base points $e_x, e_y,$ and $e_z$ of the three peripheral 3-tori of $\TT^4\setminus \Nbd{T_x\sqcup T_y\sqcup T_z}$.
These are connected to meridians $\mu_x, ~\mu_y, ~\mu_z$, and longitudes $\lambda_x, ~\lambda_y,~\lambda_z$, for  $C_x,~ C_y, C_z$.   Define three  more loops $t_x=e_x\times S^1, t_y=e_y\times S^1, t_z=e_z\times S^1$.
The fundamental groups of the three peripheral 3-tori  are generated
by $\{\mu_x,\lambda_x, t_x\}$, $\{\mu_y,\lambda_y, t_y\}$, and $\{\mu_z,\lambda_z, t_z\}$.  These are connected to  $e$ by the line segments $\rho_x,\rho_y,\rho_z$.

 \medskip

  Let $\TT^4_\sur$ denote  the closed symplectic manifold obtained from $\TT^4$ by  $-1$ Luttinger surgery  on   $T_x$ along $\lambda_x$  and $-1$ Luttinger surgery  on  $T_y$ along $t_y$ \cite{Luttinger}. A smooth description is to fill the two boundary components of $\TT^4\setminus \Nbd{T_x\sqcup T_y}$ with two copies of $\TT^2\times D^2$ in such a way that in the first copy, the loop $\lambda_x\mu_x^{-1}$ bounds a disk, and in the second copy, the loop $t_y\mu_y^{-1}$ bounds a disk.
\medskip

Proposition 4.2 of \cite{K} says that 
 \begin{equation}\label{R}\pi_1(\TT^4_\sur\setminus T_z)=\langle x,y,z,t\mid   {\rm Bor, Sur,tCen}\rangle
 \text{,  and ~} \pi_1(\TT^4_\sur)=\langle x,y,z,t\mid [y,\bar x],  {\rm Bor, Sur,tCen}\rangle,
 \end{equation}
where \begin{equation*}\label{Bor}
{\rm tCen}=\{[t,x],[t,y],[t,z]\},~ {\rm Sur}:=\{  x[\bar y, z] ,t[\bar z ,x] \}, ~{\rm Bor}=\{[x,[z, \bar y]], [y, [x,\bar z ]], [z,[y,\bar x]] \}.\end{equation*}
Moreover, $\mu_x=[z,\bar y], \mu_y=[x,\bar z], $ and $\mu_z=[y,\bar x]$ in $\pi_1(\TT^4_\sur\setminus T_z)$.

\subsection{$B$ is constructed from three copies of $\TT^4_\sur$} 
The manifold $B$ is constructed as the symplectic sum \cite{Gompf} of 
two symplectic 4-manifolds $R$ and $P$, along framed genus 2 surfaces: 
\begin{itemize}
\item  The manifold $R$ is a blow-up of $\TT^4_\sur$, its genus 2 subsurface $\tilde\Sigma_{AP}$ is defined, and given a normal framing $\nu$ in \cite[Section 10.3]{K}. 
\item  The manifold $P$ is a symplectic sum of two copies of $\TT^4_\sur$ along  the tori $T_z$, its genus two subsurface is the union of two copies of the punctured torus $E\setminus \Nbd{E\cap T_z}$.
\end{itemize}

 \subsection{Properties of $R$} We recall from \cite{K} what is needed about the pair $(R,\tilde \Sigma_{AP})$ to prove Theorem \ref{thm1}.

Since $R$ is the blow up of $\TT^4_\sur$, $\pi_1(R)=\pi_1(\TT^4_\sur)$.
It contains a genus two surface $\tilde \Sigma_{AP}\subset R$ \cite{AP2}. This surface is in \cite{K} equipped with a normal framing $\nu$, and hence a $\delta$-push off $\tilde \Sigma_{AP,\delta}=\exp(\delta \nu(\tilde \Sigma_{AP})),$  designed to ensure that the following lemma holds.

\medskip

Fix a tubular neighborhood $\Nbd{\tilde \Sigma_{AP,\delta}}$ with the property that (the unperturbed surface) $\tilde\Sigma_{AP}$ lies on $\partial \Nbd{\tilde \Sigma_{AP,\delta}}$, and hence induces 
an orientation preserving diffeomorphism  $\partial \Nbd{\tilde \Sigma_{AP,\delta}}=  \tilde\Sigma_{AP,\delta}\times S^1$, well defined up to isotopy fixing $\tilde\Sigma_{AP}$. See \cite[Lemma 5.1]{K}. Loops $\xi,\zeta,\tau$ on $\tilde \Sigma_{AP}$ satisfying 
 $[y,\bar\xi][\zeta,\tau]=1$ in $\pi_1(\tilde \Sigma_{AP})$, and a based meridian $\mu_{R,\delta}\subset R\setminus \tilde\Sigma_{AP,\delta}$ are defined in Section 10 of \cite{K}.  It is proven that $\xi=x^2$ in $\pi_1(R)$ and, furthermore:
 \begin{lem}[Lemma  10.6 of \cite{K}] \label{dicyAF2}

There exist  integers $k_1,k_2$ so that the loops
 $ x,  y, z,  t ,  \zeta,\tau,\mu_x,\mu_{R,\delta}$  
in  $R\setminus \tilde\Sigma_{AP,\delta}$
satisfy:

\begin{tasks}[style=enumerate, item-format={\normalfont}, after-item-skip=-1mm](4)
 \task[(a)]~ $\mu_{R,\delta}=[y,\bar x]$,
 \task[(b)]~ $[y,\mu_{R,\delta}]=1$,
 
\task[(c)]~
  $\tau=\mu_{R,\delta}^{k_1}   t \mu_{R,\delta}^{-k_1},$ 
\task[(d)]~ $[\tau, y]=1$, 
\task[(e)]~$[z,\bar y]=\mu_x$, 

\task[(f)]~ $ 
\zeta=\mu_{R,\delta}^{k_2}   z \mu_{R,\delta}^{-k_2}$, 

\task[(g)]~   $x=\mu_x$,
\end{tasks}
 in  $\pi_1(R\setminus \tilde\Sigma_{AP,\delta},e).$
\end{lem}

\subsection{The manifold $P$} \label{Psub} Our proof of Theorem \ref{thm2}
requires information about $\pi_1(P\setminus \Sigma_P)$
not proved in \cite{K} (or available in the literature), namely Proposition \ref{Pcomp} below. We recall from \cite{K} what we need about the construction of the pair $(P,\Sigma_P)$.

\medskip

  Take two copies $\TT^{4\prime}_\sur,\TT^{4\prime\prime}_\sur$ of $\TT^4_\sur$. Any   point-set in $\TT^4_\sur$ will have its $'$ and $''$  counterparts in $\TT^{4\prime}_\sur$ and $\TT^{4\prime\prime}_\sur$.   
  Endow $E'$   with the normal vector field $\nu' =\tfrac{\partial}{\partial z} + \tfrac{\partial}{\partial t}$ and
 $E''$    with the vector field $\nu'' =\tfrac{\partial}{\partial z} - \tfrac{\partial}{\partial t}$. 
The $\delta$-push offs $E'_\delta:=\exp(\delta \nu'(E'))$ and $E''_\delta:=\exp(\delta \nu''(E''))$ with respect to these normal vector fields  and the standard flat metric on $\TT^4$ are
 \begin{equation}\label{pu}E'_{\delta}=\TT^2\times (\delta,\delta)\text { and } 
 E''_{\delta}=\TT^2\times (\delta,-\delta).\end{equation}
 The manifold $P$ is defined as the symplectic sum \cite{Gompf} of  $\TT^{4\prime}_\sur$ and $\TT^{4\prime\prime}_\sur$ along the symplectic tori 
 $T_z',T_z''$
 \begin{equation}\label{SVK1}P:=\TT^{4\prime}_\sur\setminus \Nbd{T_z'}\cup_\phi
 \TT^{4\prime\prime}_\sur\setminus \Nbd{T_z''}.\end{equation}
The (linear) gluing diffeomorphism $\phi:\partial\Nbd{T'_z}=T'_z\times S^1\to \partial\Nbd{T''_z}=T''_z\times S^1$, given by $\phi(z,t,\theta)=(t,-z,-\theta)$, induces
$$\phi(z')=\bar t'', \phi(t')= z '', \phi(\mu_{T_z'})=\bar\mu_{T_z''} $$
on fundamental groups of the boundary 3-tori,
 and ensures that $\nu'\cup\nu''$ (smoothly) frames the genus two surface $\Sigma_{P}=E_0'\cup_\partial E_0''$, where $E_0=E\setminus \Nbd{T_z}$, a punctured torus. The  push off of $\Sigma_P$ is given by
 \begin{equation}\label{SVK2}\Sigma_{P,\delta}= E_{0,\delta}'\cup_\partial E_{0,\delta}''\subset P.\end{equation}  
Proposition 2.1 of \cite{K} shows the meridians satisfy $\mu_{T_z'}=[y',\bar x']$ and $\mu_{T_z''}=[y'',\bar x'']$. 
Lemma 6.2 of \cite{K}  states 
\begin{equation}\label{pi1P}\pi_1(P)=
 \langle z', x' ,y',t' ,
 z'', x'', y'',t''
 \mid  {\rm Bor}',~   {\rm tCen}',~   {\rm Sur}', {\rm Bor}'',~   {\rm tCen}'',~   {\rm Sur}''~{\rm Gl}  \rangle,
\end{equation}
where $ {\rm Gl}=\{~ z'= \bar t'', ~ t'= z'', [y',\bar x'][y'',\bar x'']\}. $
The surface $\Sigma_P$ lies in $\partial\Nbd{\Sigma_{P,\delta}}$, and
\begin{equation}\label{eq2.5}
\pi_1\big(\partial\Nbd{\Sigma_{P,\delta}}\big)=\langle x',y', x'',y''\mid [y',\bar x'][y'',\bar x'']\rangle\times \ZZ\langle\mu_{P,\delta}\rangle.
\end{equation}

%  Note that the torus $\{(0,0,z,t)\}$ in $\TT^{4\prime}_\sur\setminus \Nbd{T_z'}\subset P$  intersects $\Sigma_{P,\delta}$ transversely in the single point
%$(0,0,\delta,\delta)$.
 
\section{$B\setminus \Sigma$ is simply connected}
Choose $\delta>0$   small enough so that 
 $  \Sigma_{P,\delta}$  is embedded and choose  the tubular neighborhood $\Nbd{  \Sigma_{P,\delta}}$ so that $  \Sigma_{P}$  lies
 on its boundary, and so that 
 $\tilde  \Sigma_{AP,\delta}$  is embedded and $ \tilde \Sigma_{AP}$  lies
 on $\partial \Nbd{\tilde  \Sigma_{AP,\delta}}$.
 
  The loops $\xi, y, \zeta, \tau$ lie on $\tilde \Sigma_{AP}$ and are identified with the loops
 $y'', y''\bar x'' \bar y'', y'\bar x' \bar y', \bar y'$ on $\Sigma_P$
 by a diffeomorphism $\psi:\partial\Nbd{\Sigma_{P,\delta}}\to \partial\Nbd{\tilde \Sigma_{AP,\delta}}$ which also  takes the meridian $\mu_{P,\delta}$ to $\mu_{R,\delta}^{-1}$.  See Lemma 5.1 and Definition 10.7 in \cite{K} for more details.

  The manifold $B$ is a symplectic sum of $P$ and $R$ using $\psi$ \cite{Gompf}. As a smooth manifold, 
\begin{equation}\label{SVK}
B=P\setminus \Nbd{\Sigma_{P,\delta}} \cup_\psi R\setminus\Nbd{\tilde \Sigma_{AP,\delta}}.
\end{equation}
Its symplectic structure is well defined up to deformation. It is shown to be symplectically minimal in \cite{K}.  Note that a copy of $\Sigma_P=\tilde\Sigma_{AP}$
can be found in $B$, since these are identified by $\psi:\partial\Nbd{\Sigma_{P,\delta}}\to \partial\Nbd{\tilde \Sigma_{AP,\delta}}$.    This surface, which we call $\Sigma$, is symplectic in $B$ \cite{Gompf}.

\begin{thm} \label{thm1}The minimal symplectic 4-manifold $B$
 contains a framed symplectic genus two surface $\Sigma$ with simply connected complement.  The complement $B\setminus \Sigma$  contains a nullhomologous Lagrangian torus $T$ satisfying $\pi_1\big (B\setminus\Nbd{\Sigma\sqcup T}\big)=\ZZ$.
\end{thm}

 \subsection{Some relations in $\pi_1(P\setminus \Sigma_{P,\delta})$}
 
The following proposition is needed in our  proof of Theorem \ref{thm1}.
 Four of these relations are  established in \cite[Lemma 6.7]{K}. 
\begin{prop} \label{Pcomp} The eleven relations 
 $$z'=\bar t'',~ z''= t', ~[t' , y' ]=1, ~[t' ,x' ]=1,~[t'', y'']=1, ~[t'',x'']=1,  $$
 $$ ~x'=[z',\bar y'], ~x''=[z'',\bar y''], ~t'=[x', \bar z'], ~t''=[x'', \bar z''], \text{ and }~\mu_{P,\delta}=\alpha[z', t']^{\pm 1}\bar\alpha \text{ for some } \alpha$$  hold in $\pi_1(P\setminus \Sigma_{P,\delta})$.\footnote{ Four of these  are established in \cite[Lemma 6.7]{K}. }
\end{prop}

\noindent{\em Proof.} The first two relations correspond to the gluing relations Gl, and hence follow from the Seifert-Van Kampen theorem, applied to the decomposition (\ref{SVK1}). 

 The relations $[t',x'], $ $[t'', x'']$, $[t', y']$,  and $[t'', y'']$ hold in $\pi_1(\TT^{4\prime}_\sur\setminus (E_{0,\delta}'\cup T_z'))$ or 
 $\pi_1(\TT^{4\prime\prime}_\sur\setminus (E_{0,\delta}''\cup T_z''))$ by Theorem 9.2 of \cite{K}, which is a restatement, in different notation, of Theorem 2 of \cite{BK}.    It follows by the  Seifert-Van Kampen theorem that these relations 
hold in $\pi_1(P\setminus \Sigma_{P,\delta})$, by inclusion of each half in the decomposition (\ref{SVK1}).

 \begin{wrapfigure}[13]{r}{0.35\textwidth}
 \begin{center}
  \vskip-.4in
 \includegraphics[width=2in]{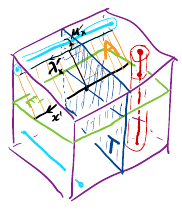}
 \vskip-.2in
 \caption{\label{figAfig}}
 \end{center}
 \end{wrapfigure}
 The proof of the surgery relation  $x'=[z',\bar y']$ can be found in Figure \ref{figAfig}.   The figure illustrates the fundamental domain $[-\pi,\pi]^3$ for $\TT^{3\prime}\times \{0\}\subset \TT^{4\prime}$. The two blue curves are the circles $C'_x,C'_y$ and the red circle is $C_z'$. An annulus $A$ is illustrated, which  
provides a based homotopy in $\TT^{3\prime}\setminus(C_x'\sqcup C_y'\sqcup C_z')$  from $x'$ to the longitude $\lambda_x'$ of $C_x'$. The based meridian $\mu_x'$
for $C_x'$ (and $T_x'$) is also illustrated.  Since $$\big(\TT^{3\prime}\setminus(C_x'\sqcup C_y'\sqcup C_z')\big)\times S^1=\TT^{4\prime}\setminus (T_x'\sqcup T_y'\sqcup T_z')\subset \TT^{4\prime}_\sur,\hskip2in$$ 
the annulus $A$  lies in $\TT^4_\sur$.

The  relation imposed by $-1$ Luttinger surgery on $T_x'$  along $x'$ is $\lambda_x'\mu_x'^{-1}=1$. The annulus $A$ lies in the complement of $E'_{0,\delta}$ by (\ref{pu}), and therefore $x'=\lambda_x'=\mu_x'$ in 
$\pi_1(\TT^{4\prime}_\sur\setminus \Nbd{E'_{0,\delta}\cup T_z'})$.   The torus $0\times \TT^2\times 0$, labeled $T$ in Figure \ref{figAfig},  lies in the complement of $E'_{0,\delta}\cup T_z'$ by (\ref{pu}), and therefore the meridian $\mu_x'$ equals $[z',\bar y']$ in  $\pi_1(\TT^{4\prime}_\sur\setminus \Nbd{E'_{0,\delta}\cup T_z'})$.  Hence $x'=[z',\bar y']$ in $\pi_1(\TT_\sur^{4\prime}\setminus \Nbd{E'_{0,\delta}\cup T_z'})$.  It follows  that $x'=[z',\bar y']$
holds in $\pi_1(P\setminus \Sigma_{P,\delta})$  by inclusion;  see (\ref{SVK1}).  The identical argument shows that  $x''=[z'',\bar y'']$ in $\pi_1(P\setminus \Sigma_{P,\delta})$.
 
 \medskip
 
   \begin{wrapfigure}[11]{r}{0.35\textwidth}
 \begin{center}
  \vskip-.4in
 \includegraphics[width=2in]{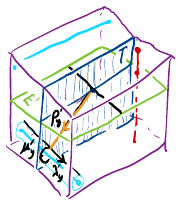}
 \vskip-.2in
 \caption{\label{figBfig}}
 \end{center}
 \end{wrapfigure}
 Figure \ref{figBfig} illustrates the meridian and longitude of $C_y'$.   Also illustrated is the straight line segment $\rho'_y$ from the base point to a point on the boundary of the neighborhood of $C_y'$.
 
Recall that  $t_y'$ denotes the circle $\rho_y'(1)\times S^1$.
The  relation imposed by $-1$ Luttinger surgery on $T_y'$  along $t_y'$ is $t_y'\mu_y'^{-1}=1$. The annulus $\rho_y'\times S^1$ lies in the complement of $\Nbd{E'_{0,\delta}\cup T_z'}$ by (\ref{pu}), and therefore $t_y'=t'$ and hence $t'=\mu_y'$ in $\pi_1(\TT^{4\prime}_\sur\setminus \Nbd{E'_{0,\delta}\cup T_z'})$.   The torus $S^1\times 0\times S^1\times 0$, labeled $T$ in Figure \ref{figBfig}, lies in the complement of $E'_{0,\delta}$ by (\ref{pu}), and therefore   $\mu_y'$ equals $[x',\bar z']$ in  $\pi_1(\TT^{4\prime}_\sur\setminus \Nbd{E'_{0,\delta}\cup T_z'})$.  Hence $t'=[x',\bar z']$ in $\pi_1(\TT^{4\prime}_\sur\setminus \Nbd{E'_{0,\delta}\cup T_z'})$.  It follows  that $t'=[x',\bar z']$
holds in $\pi_1(P\setminus \Sigma_{P,\delta})$.  The identical argument shows that  $t''=[x'',\bar z'']$ in $\pi_1(P\setminus \Sigma_{P,\delta})$.
  
 For the last assertion, observe that the torus $\{(0,0,z,t)\}$ 
intersects $E'_{0,\delta}$ transversely once at the point $(0,0,\delta,\delta)$ and misses $T_z'$. Hence the meridian $\mu_{P,\delta}$ is, up to orientation, freely homotopic to the commutator $[z',t']$.
 \qed

 \subsection{Proof that $B\setminus \Sigma$ is simply connected} \label{sec3.2}

 \begin{lem}\label{lem3.2}
 The manifold $B\setminus \Nbd{\Sigma}$ is homotopy equivalent to the union 
 $$
P\setminus \Nbd{\Sigma_{P,\delta}} \cup_{ \psi|_\Sigma }R\setminus\Nbd{\tilde \Sigma_{AP,\delta}},
 $$
 where $ \psi|_\Sigma :\Sigma_P\to \tilde\Sigma_{AP}$ is the restriction of $\psi:\Sigma_P\times S^1=\partial\Nbd{\Sigma_{P,\delta}}\to \tilde\Sigma_{AP}\times S^1=\partial\Nbd{\tilde\Sigma_{AP,\delta}}$.
\end{lem}
\begin{proof}
It is straightforward to see that  $B\setminus \Nbd{\Sigma}$ is homeomorphic to 
the union of $P\setminus \Nbd{\Sigma_{P,\delta}}$ and $R\setminus\Nbd{\tilde \Sigma_{AP,\delta}}$ by gluing them along 
$$  \Sigma\times [-\delta,\delta]\subset \Sigma\times S^1\cong \partial \Nbd{\Sigma_{P,\delta}}\cong \partial\Nbd{\tilde\Sigma_{AP,\delta}}.$$
\end{proof}

\noindent{\em Proof that $B\setminus \Sigma$ is simply connected.}
 Define $$ {\rm Sum}|_\Sigma := \{\zeta=y'\bar x'\bar y', \tau=\bar y', y=y''\bar x''\bar y'', \bar\xi=\bar y''\}.$$  
Lemma \ref{lem3.2}  and the SVK theorem imply that 
 $\pi_1(B\setminus \Sigma)$ is given by 
 $$\pi_1(P\setminus \Sigma_{P,\delta})*_{{\rm Sum}|_\Sigma }\pi_1(R\setminus\tilde \Sigma_{AP,\delta}).$$
 
 \medskip

Set $W=R\setminus\Nbd{\tilde\Sigma_{AP,\delta}}$.
The loops  $y $  and $\tau $ lie  on the boundary of $W$, and   
Lemma \ref{dicyAF2} (d) asserts that $[ \tau,y]=1$ in $\pi_1(W,e)$. 
The argument of Lemma 8.3 of \cite{K} applies by replacing $S$ by $R\setminus \tilde\Sigma_{AP,\delta}$,  since the first three relations in $  {\rm Sum}|_\Sigma $ coincide with the first three relations in Sum, and since, by Lemma \ref{dicyAF2}
$$[y,t] =[y,\mu_{R,\delta}^{-k_1}   \tau \mu_{R,\delta}^{k_1}] 
=\mu_{R,\delta}^{-k_1} [y,\tau]\mu_{R,\delta}^{k_1} =1$$
 in $\pi_1(R\setminus \tilde\Sigma_{AP,\delta})$.
Hence     Lemma 8.3 of \cite{K} implies that
$[\zeta, y]=1= [y'\bar x'\bar y', y'' \bar x''\bar y'']$ in $\pi_1(B\setminus \Sigma)$.  

Using Lemma \ref{dicyAF2} (b), (e), and (f), 
$1=\mu_{R,\delta}^{-k_2}[\zeta,\bar y]\mu_{R,\delta}^{k_2}=
[z,\bar y]=\mu_x$. 
    Lemma \ref{dicyAF2}   (g) implies that
$ x=1 $  in $\pi_1(B\setminus \Sigma)$.   Lemma \ref{dicyAF2}   (a) now shows that 
$\mu_{R,\delta}=1$ in $\pi_1(B\setminus \Sigma)$.
By the SVK theorem,
$$ 
\pi_1(R\setminus \tilde \Sigma_{AP,\delta})/\langle\langle \mu_{R,\delta}\rangle\rangle=\pi_1(R).
$$   
This implies that  the SVK diagram factors:
\[
\begin{tikzcd}
&\pi_1(\Sigma)\arrow[dl]\arrow[dr]\\
\pi_1(R\setminus \tilde\Sigma_{AP,\delta})\arrow[d,"i_R" ]&&\pi_1(P\setminus \Sigma_{P,\delta})\arrow[ddl,"i_P"]\\
\pi_1(R)\arrow[dr]&&\\
&\pi_1(B\setminus \Sigma)&
\end{tikzcd}\]
with   $i_R$ a surjection whose kernel is normally generated by $\mu_{R,\delta}$.      In particular, 
$${\rm Rel} =\{ [t,x], [t,y], [t,z], x=[z,\bar y], t=[x, \bar z], {\rm Bor}
\}$$
hold in $\pi_1(B\setminus \Sigma)$, since they hold in $\pi_1(R)$.

Since $x=1$, it follows that  $t=[x,\bar z]=1$.
Since $t=1$,  Lemma \ref{dicyAF2} (c)  shows $\tau=1$, which by $ {\rm Sum}|_\Sigma $ implies $y'=1$.  Proposition \ref{Pcomp} implies that  $x'=1$, and then $t'=1$, and finally $\mu_{P,\delta}=1$.
Hence the SVK diagram factors  
\[
\begin{tikzcd}
&\pi_1(\Sigma\times S^1)\arrow[dl]\arrow[dr]\\
\pi_1(R\setminus \tilde\Sigma_{AP,\delta})\arrow[d,"i_R" ]&&\pi_1(P\setminus \Sigma_{P,\delta})\arrow[d,"i_P"]\\
\pi_1(R)\arrow[dr]&&\pi_1(P)\arrow[dl]\\
&\pi_1(B\setminus \Sigma)&
\end{tikzcd}\]
with $i_P$ and $i_R$ surjections.  Therefore, $\pi_1(B\setminus \Sigma)$ is generated by 
$x,y,z,t,x',y',z',t',x'',y'', z'', t''$, and  Sur$'$ tCen$'$, Sur$''$, and tCen$''$ hold in  
 $\pi_1(B\setminus \Sigma)$. Moreover, $1=x=t=y'=x'=t'$.

 \medskip
 
Next, $\xi=x^2$ in $\pi_1(R)$, so that, using ${\rm Sum}|_\Sigma $,
$y''= \xi= x^2=1$ in $\pi_1(B\setminus \Sigma)$.
Also,  Gl implies that $z''= t'=1$.
The relation    $t''=[x'',\bar z'']$ in Sur$''$ now gives $t''=1$, and then Gl implies $z'=1$.  Since  $x'=1$, ${\rm Sum}|_\Sigma $  shows that $\zeta=1$, which gives $z=1$ by Lemma \ref{dicyAF2}.
 
 \medskip
 Since $ {\rm Sum}|_\Sigma $   implies that $x''=\bar y$, 
 it remains to show that the generator  $x''$ is killed. 
 The remaining surgery relation is $x''=\mu_x''$, with $\mu_x''=[z'',\bar y'']$. Since $z''=1$, it follows that $x''=1$.  Hence all  generators are killed  and   $B\setminus \Sigma$ is simply connected.
\qed

\medskip

\subsection{The nullhomologous Lagrangian torus $T\subset B\setminus \Sigma$}\label{sec3.3}
The last surgery relation invoked in the cancellation sequence of the last paragraph of the previous section is $x''=\mu_x''$, where $\mu_x''=[z'', \bar y'']$, corresponding to $-1$ Luttinger surgery on $T_x''\subset P\setminus\Nbd{\Sigma}\subset B\setminus\Nbd{\Sigma}$,  

More generally, given any relatively prime triple $(p,q,r)$ one can construct a smooth closed 4-manifold $B_{p,q,r}$ by performing the torus surgery 
inducing $(x'')^p (t_x'')^q=(\mu_x'')^r$ at this last step.  The resulting 4-manifold $B_{p,q,r}$ contains $\Sigma$.

 Notice that $B=B_{1,0,1}$. 
Furthermore, $B_{\pm 1, q,r}\setminus \Sigma$ is simply connected by the identical calculation as above, and, more generally, 
$\pi_1(B_{p,q,r})=\pi_1(B_{p,q,r}\setminus \Sigma)$ is cyclic of order $|p|$ for $p\not=0$, and infinite cyclic for $p=0$, generated by $x''=\bar y$.  

The Luttinger surgeries are $B_{p,q,\pm 1}$; these are symplectic 4-manifolds with cyclic fundamental group. 

The manifold $B_{0,0,1}$ corresponds to {\em not } performing a  surgery on $T_x''$. Hence $\pi_1(B_{0,0,1}\setminus\Nbd{T_x''})\cong \pi_1(B_{0,0,1}) \cong\ZZ$, generated by $x''$.  

\medskip

\noindent{\em Proof of the second half of Theorem \ref{thm1}.}
Denote by $T\subset B =B_{1,0,1}$ the 2-torus which forms the core of the replaced $T^2\times D^2$ in the last surgery on $B_{0,0,1}$  along $T_x''$.  Note that $T$ is Lagrangian, since $B$ is obtained by Luttinger surgery along the Lagrangian $T_x''$ in $B_{0,0,1}$.  Then $\pi_1(B\setminus T)=\pi_1(B\setminus (\Sigma\sqcup T))\cong \ZZ\langle x''\rangle$.

Since the last surgery kills $x''$ but preserves the Euler characteristic, 
it follows that this surgery reduces the second Betti number by two. The surgery is localized near the torus, and hence the torus
 $T$  is  nullhomologous in $B$.   By construction $T$ misses $\Sigma$.  This concludes the proof of  Theorem \ref{thm1}.\qed

\section{Proof of Theorem \ref{thm2}}

We show how to use Theorem \ref{thm1}  and Proposition \ref{Pcomp} to prove Theorem \ref{thm2} and we outline how to use it to show that there exist infinitely many smooth structures in each homeomorphism class of $B_k$.  The purpose of this section  is to indicate the ease with which the pair $(B,\Sigma)$ with ${\pi_1(B\setminus \Sigma)=1}$ introduced above can be used to produce simply connected exotica via {\em reverse engineering}, to advertise this exotica-producing machine, and contrast it with the more familiar {\em knot surgery} method, also due to Fintushel-Stern \cite{FS5}.

 \medskip
 
\noindent{\em Proof of Theorem \ref{thm2}.}  We proceed by induction.  The case $k=0$ is covered by Theorem \ref{thm1}. Next, just as in Lemma \ref{lem3.2}, $B_k\setminus \Nbd{\Sigma}$
is homotopy equivalent to $(B_{k-1}\setminus \Nbd{\Sigma})\cup_\Sigma (P\setminus \Nbd{\Sigma_P}).$ By induction $B_{k-1}\setminus \Nbd{\Sigma}$ is simply connected, and hence by the SVK theorem and  the fact that the loops $x',y',x'', y''$ lie on $\Sigma_P\subset \partial \Nbd{\Sigma}$,
$$\pi_1(B_k\setminus \Nbd{\Sigma})=\pi_1(P\setminus \Nbd{\Sigma_P})/\langle\langle x',y' , x'', y''\rangle\rangle.$$
Proposition \ref{Pcomp} implies that $t'=1, t''=1, $ and then $z'=1, z''=1$ and finally $\mu_{P,\delta}=1$ in this quotient.  Hence:
\begin{align*}\pi_1(B_k\setminus \Nbd{\Sigma})
&= \pi_1(P\setminus \Nbd{\Sigma_P})/\langle\langle x',y' , x'', y'',\mu_{P,\delta},z',t',z'',t'' \rangle\rangle\\
&=\pi_1(P)/\langle\langle x',y' , x'', y'',z',t',z'',t'' \rangle\rangle=1,
\end{align*}
the last step by (\ref{pi1P}).  

\medskip

Thus we have shown that $B_k$ is a symplectic manifold containing a symplectic framed genus two surface $\Sigma$ with simply connected complement. 
Minimality of $B_k$ follows from Usher's theorem \cite{Usher}; see \cite[Appendix A]{K}. 
The Euler characteristic is given by $e(B_k)=4k+5$ by the Mayer-Vietoris sequence and the signature by $\sigma(B_k)=-1$ by Novikov additivity. Since even unimodular forms have even rank, the intersection form of $B_k$ is odd, and therefore by Freedman's theorem \cite{Freedman} $B_k$ is homeomorphic to $(2k+1)\CP^2\#(2k+2)\bCP^2$.
Symplectic minimality implies smooth minimality by the
Seiberg--Witten results of Taubes \cite{Taubes, Taubes2}, with the extension to the $b^+=1$ case, needed here,  supplied by Li and
Liu \cite{Li,Liu, Li-Liu2,Li-Liu}.  Hence $B_k$ is not diffeomorphic to 
$(2k+1)\CP^2\#(2k+2)\bCP^2.$  \qed

\medskip

\subsubsection{The nullhomologous torus $T$} One can use an argument due to Fintushel-Stern \cite{FS1} (see \cite[pp.~343--345]{BK3}), which is based on work of Taubes \cite{Taubes} and Morgan-Mrowka-Szabo \cite{MMS}, 
to show that, for any $k\ge 0$, replacing $B$ by $B_{1,0,n}$ in the construction of $B_k$ results in 
a set $\{B_{k,n}\}_{n\in\ZZ}$ which contains an infinite subset of pairwise non-diffeomorphic 4-manifolds, each homeomorphic
to $(2k+1)\CP^2\#(2k+2)\bCP^2$, and each containing a framed smooth genus two surface $\Sigma$ with simply connected complement, proving Corollary \ref{cor:infinite-many}.   In particular, it is the surgeries on $T$ that produce the infinitely many homeomorphic but pairwise non-diffeomorphic smooth 4-manifolds.
More generally, given an appropriate minimal symplectic 4-manifold $M$ containing a framed symplectic genus two surface $\Sigma$, one can show that the set of surface sums $\{B_{k,n}\#_\Sigma M \}$
contains infinitely many pairwise distinct diffeomorphism types, each related by a single torus surgery along $T\subset B_{k}\#_\Sigma M$.
These have Euler characteristic $\chi=\chi(M)+4k+9$, signature $\sigma=\sigma(M)-1$,
and fundamental group $\pi=\pi_1(M)/\langle\langle\pi_1 \Sigma \rangle\rangle$.

%\appendix

 \end{document}